\documentclass[11pt,a4paper]{article}
\usepackage[T1]{fontenc}
\usepackage{lmodern,amsmath,amssymb,amsthm}
\usepackage[margin=28mm]{geometry}
\usepackage[hidelinks]{hyperref}

\newtheorem{theorem}{Theorem}
\newtheorem{proposition}[theorem]{Proposition}
\newtheorem{corollary}[theorem]{Corollary}
\newtheorem{lemma}[theorem]{Lemma}
\theoremstyle{remark}
\newtheorem{remark}[theorem]{Remark}

\DeclareMathOperator{\rad}{rad}
\DeclareMathOperator{\Disc}{disc}
\DeclareMathOperator{\Spec}{Spec}
\newcommand{\Q}{\mathbb Q}
\newcommand{\Z}{\mathbb Z}
\newcommand{\OK}{\mathcal O_K}

\title{The \(abc\) conjecture over \(\Q\)
       and orders in \(\Q(\sqrt[3]{2})\)}

\author{Xavier Roulleau}
\date{8 December 2026}

\begin{document}
\maketitle

\begin{abstract}
Motivated by Sheng-Li Tan's correspondence
between triple cover data on varieties
and coprime triples of line bundle sections
satisfying \(a+b=c\), we show that the
\(abc\) conjecture over \(\Q\) is equivalent
to its restriction to triples
\((x^3,y^2,z^2)\) arising from primitive
positive solutions of \(x^3+y^2=z^2\)
with \(x\) even.
An explicit substitution takes a primitive
triple \(a+b=c\) to one in this family
with \(z^2\asymp c^{18}\) and
\(\rad(xyz)\ll c^{17}\rad(abc)\).
The exponents 17 and 18 reflect,
respectively, the ramification structure
and the degree of a Belyi map.
For every triple in the restricted family,
the real root of \(W^3+3xW+2y\)
generates the same field
\(K=\Q(\sqrt[3]{2})\)
and gives an order of index \(z\) in \(\OK\).
Thus the height of the associated triple
is the square of the index of the
corresponding order.
The discriminant--index formula separates
the fixed contribution of the field
discriminant from the variable contribution
of the index. In particular, away from
\(2\) and \(3\), the prime divisors of
the discriminant of the order are exactly
those dividing its index.
As a consequence, the \(abc\) conjecture
over \(\Q\) is equivalent to its restriction
to primitive triples \(a+b=c\) for which
the rational cubic algebra
\(\Q[W]/(W^3+3abW+2ab^2)\)
is isomorphic to \(K\).
We also show that known unconditional
lower bounds for the height-to-radical
ratio of general \(abc\) triples yield
analogous bounds within the restricted
family.
\end{abstract}

\section{Introduction}

Throughout this paper, a primitive triple is an ordered triple
\((a,b,c)\) of positive integers satisfying \(a+b=c\) and
\(\gcd(a,b)=1\).
Its height is \(c\), and its radical is
\(\rad(abc)=\prod_{p\mid abc}p\).
 The \(abc\) conjecture over \(\Q\) asserts that,
for every \(\varepsilon>0\), all such primitive triples satisfy
\(c\ll_\varepsilon\rad(abc)^{1+\varepsilon}\). We consider triples
for which the first summand is an even cube and both the second
summand and the sum are squares.

\begin{theorem}\label{thm:main}
The \(abc\) conjecture over \(\Q\) is equivalent to the following
assertion. For every \(\varepsilon>0\), there exists a constant
\(C_\varepsilon>0\) such that
\[
  z^2\le C_\varepsilon\,\rad(xyz)^{1+\varepsilon}
\]
for all positive integers \(x,y,z\) satisfying \(x^3+y^2=z^2\),
\(\gcd(x,y)=1\), and \(x\) even.
\end{theorem}

The implication from unrestricted \(abc\) follows by applying it to
\((x^3,y^2,z^2)\). For the converse, Proposition~\ref{prop:transfer}
constructs, from \emph{each} primitive \(a+b=c\), a triple in the
restricted family satisfying
\[
 z^2\asymp c^{18},\qquad \rad(xyz)\ll c^{17}\rad(abc).
\]
The constants are absolute. The difference \(18-17=1\) is what
recovers a bound for \(c\) in terms of \(\rad(abc)\) with exponent
arbitrarily close to one. The two estimates follow from a substitution
on a rational parameter line. Its ramification explains both exponents.

There is an arithmetic interpretation of the height in this theorem.
For every solution in the statement, let \(\alpha\) be the real root of
\(P_{x,y}(W)=W^3+3xW+2y\). We shall prove that
\[
  \Q(\alpha)=K=\Q(\sqrt[3]{2}),\qquad [\OK:\Z[\alpha]]=z.
\]
The entries of each triple lie in \(\Z\), and its height is the
square of the index of the corresponding order in \(K\).
To see why this particular order matters, we
describe the triple-cover construction that led to the question.

\paragraph{From a triple cover to an integral model.}
Our starting point is Tan's description of triple covers
and their relation to triples satisfying \(a+b=c\)
\cite[Section~1]{Tan}.
Let \(X\) be a variety over a field of characteristic zero
and \(M\) a line bundle on \(X\).
Sections \(s\in H^0(X,M^{\otimes2})\) and
\(t\in H^0(X,M^{\otimes3})\) define a closed subscheme
of the total space of \(M\) by the equation
\(W^3+3sW+2t=0\).
Each term is valued in the pullback of \(M^{\otimes3}\).
In a local trivialization the equation is monic, so the
subscheme is finite flat of degree three over \(X\).
Its discriminant is the section
\(\Delta=-108(s^3+t^2)\) of \(M^{\otimes6}\).
Thus \(s^3+t^2=-\Delta/108\) is a relation of the form
\(a+b=c\) between sections of the same line bundle.

Tan's analysis of the normalization of such cubic models
suggests the following arithmetic question.
Given an ordered primitive triple of positive integers \(a+b=c\),
we call a pair of positive integers \((s,t)\) an
\emph{integral presentation} of this triple if
\[
 (a,b,c)=\frac{1}{g}(s^3,t^2,s^3+t^2),
 \qquad g=\gcd(s^3,t^2).
\]
If \(W^3+3sW+2t\) is irreducible with root \(\gamma\)
and \(L=\Q(\gamma)\), then
\[
 -108(s^3+t^2)=\Disc(L)\,[\mathcal O_L:\Z[\gamma]]^2.
\]
We thus ask, for each prime dividing the polynomial discriminant,
whether it ramifies in \(L/\Q\), divides the index, or both.

Here we answer the question for \(s=x,\ t=y\) in
Theorem~\ref{thm:main}.
This choice gives \(g=1\) and \(\Disc(P_{x,y})=-108z^2\).
The smallest example, \((x,y,z)=(2,1,3)\), gives \(W^3+6W+2\),
with root \(\theta-\theta^2\) for \(\theta=\sqrt[3]{2}\).

Tan's correspondence between triple cover data and coprime
triples \cite[Proposition~1.2]{Tan} has a simple arithmetic
counterpart.
Every ordered primitive triple admits an integral presentation:
one can take \(s=ab\) and \(t=ab^2\).
This gives \(g=a^2b^3\) and polynomial discriminant
\(-108a^2b^3c\).
When the associated cubic polynomial \(W^3+3sW+2t\)
is irreducible, let \(\gamma\) be its real root.
The order \(\Z[\gamma]\) in the cubic field
\(L=\Q(\gamma)\) depends on the choice of the integral
presentation \((s,t)\).
Replacing \((s,t)\) by \((k^2s,k^3t)\) multiplies the root
by \(k\) and leaves the reduced triple unchanged.
In fact, if \((s,t)\) and \((s',t')\) are two integral
presentations of the same ordered triple, put \(A=s'/s\)
and \(B=t'/t\).
Then \(A^3=B^2\), so \(k=B/A\in\Q_{>0}\) gives
\(A=k^2,\ B=k^3\).
Consequently the isomorphism class of the rational cubic
algebra depends only on the ordered triple.
For a positive \emph{integer} \(k\) and a cubic
algebraic integer \(\gamma\), the two power bases give
\([\Z[\gamma]:\Z[k\gamma]]=k^3\).
On \((a,b,c)=(x^3,y^2,z^2)\), the choice \((ab,ab^2)\)
is obtained from \((x,y)\) by taking \(k=xy\).
Its order has index \((xy)^3z\) in \(\OK\)
by Proposition~\ref{prop:index}.
Thus the first presentation recovers the height of the triple
as the square of the index, while the second recovers its
radical as the radical of the index.
For the restricted family, the two quantities involved in
the \(abc\) conjecture can therefore be expressed in terms
of indices of orders in the same cubic field.

Section~\ref{sec:orders} parametrizes the primitive solutions
of \(x^3+y^2=z^2\) with \(x\) even and computes the indices
of the associated orders.
In Section~\ref{sec:transfer}, we use a Belyi map to
construct a triple in the restricted family from an arbitrary
primitive triple \(a+b=c\).
By comparing the heights and radicals of these two triples,
we prove the converse implication in Theorem~\ref{thm:main}.
Finally, Section~\ref{sec:consequences} constructs triples
with large height-to-radical ratios and determines the
asymptotic number of triples in the restricted family
of bounded height.

\paragraph{Use of artificial intelligence.}
Motivated by Tan's paper \cite{Tan}, the author
began investigating possible connections between
triple covers and the \(abc\) conjecture several
years ago.
ChatGPT was used as an assistant in the development
of the mathematical arguments and in the preparation
of this manuscript.
The author has carefully reviewed and verified
the mathematical arguments and takes full
responsibility for the contents of this paper.

\section{Primitive solutions and their cubic orders}\label{sec:orders}
Let us study positive integer solutions of the generalized
Fermat equation of signature \((3,2,2)\):
\begin{equation}\label{eq:fermat}
  x^3+y^2=z^2.
\end{equation}
We call such a solution primitive if \(\gcd(x,y)=1\) (then \(x,y,z\) are pairwise coprime). 
To each primitive
solution, we associate the polynomial
\[
  P_{x,y}(W)=W^3+3xW+2y.
\]
The signature \((3,2,2)\) in Equation~\eqref{eq:fermat} belongs to the spherical cases of the
generalized Fermat equation studied by Beukers \cite{Beukers}.
As we will see, the factorization \(x^3=(z-y)(z+y)\) provides a direct
parametrization of the primitive positive integer solutions.
It also allows us to determine precisely when the associated
cubic polynomial \(P_{x,y}\) is irreducible over \(\Q\).

\begin{proposition}\label{prop:param}
The primitive solutions with \(x\) even are exactly
\[
  x=2uv,\qquad y=|u^3-2v^3|,\qquad z=u^3+2v^3,
\]
where \(u,v>0\) are coprime and \(u\) is odd. The pair \((u,v)\) is
unique. The polynomial \(P_{x,y}\) is irreducible and its real root
generates \(\Q(\sqrt[3]{2})\). For primitive solutions with \(x\) odd,
the polynomial \(P_{x,y}\) is reducible.
\end{proposition}

\begin{proof}
If \(x\) is even, \(y,z\) are odd and coprime. The two integers
\((z+y)/2\) and \((z-y)/2\) are positive and coprime. Since their
sum is the odd integer \(z\), they have opposite parity.

Let \(O\) and \(E\) denote, respectively, the odd and the even
integer among \((z+y)/2\) and \((z-y)/2\). They satisfy
\[
  OE=2(x/2)^3.
\]
Since \(O\) and \(E\) are coprime, every odd prime occurs in either
\(O\) or \(E\) with exponent divisible by three, while
\(v_2(E)\equiv1\pmod3\). Thus there are unique positive integers
\(u,v\) such that \(O=u^3\) and \(E=2v^3\). Consequently,
\[
  x=2uv,\qquad y=|u^3-2v^3|,\qquad z=u^3+2v^3.
\]
Moreover, \(\gcd(u,v)=1\) and \(u\) is odd.
Conversely, these formulas satisfy the equation by a difference
of squares. No prime dividing \(2uv\) divides \(u^3-2v^3\), so
the solution is primitive.

Let \(\theta=\sqrt[3]{2}\) and put \(\beta=u\theta-v\theta^2\).
Expanding \(\beta^3\) gives
\[
  \beta^3+6uv\beta=2(u^3-2v^3).
\]
Since \(y=|u^3-2v^3|>0\), one of \(\beta,-\beta\) is a root of
\(P_{x,y}\). It is the unique real root \(\alpha\), since \(x>0\)
and \(P'_{x,y}(W)=3W^2+3x>0\) for real \(W\). Linear independence
of \(1,\theta,\theta^2\) over \(\Q\) shows that \(\beta\) is
irrational. It therefore generates the cubic field \(K=\Q(\theta)\),
as does \(\alpha\).

If \(x\) is odd, \(z-y\) and \(z+y\) are odd and coprime.
Their product is \(x^3\), so write them as \(r^3\) and \(s^3\),
respectively. Then \(x=rs\), \(2y=s^3-r^3\), and \(r-s\) is
a rational root of \(P_{x,y}\).
\end{proof}

\paragraph{Geometric interpretation.}
The surface \(S=\{x^3+y^2=z^2\}\) has a singularity of type
\(A_2\) at the origin. Setting \(A=z+y\) and \(B=z-y\) gives
\(AB=x^3\). Over \(\mathbb C\), this surface is the quotient of
\(\mathbb A^2\) by the cyclic group of order three acting as
\[
  (u,v)\longmapsto(\zeta u,\zeta^{-1}v),
  \qquad \zeta^3=1.
\]
Indeed, the invariant ring is generated by \(uv,u^3,v^3\).
The formulas
\[
  x=2uv,\qquad y=u^3-2v^3,\qquad z=u^3+2v^3
\]
give an explicit realization of this quotient, with \(y\) signed.
Taking its absolute value recovers the positive solutions in
Proposition~\ref{prop:param}. This explains the degrees \(2,3,3\)
and the relation between the three expressions. The quotient map
has degree three, so it is not a birational parametrization of
\(S\). The arithmetic content of the proposition is that every
primitive positive solution with \(x\) even admits this
representation, up to changing the sign of \(y\). Establishing
this fact requires the coprimality and parity arguments above.

\paragraph{The index of the associated cubic order.}
Let us now compute the index of the order \(\Z[\alpha]\)
in \(\OK\), where \(\alpha\) is the real root of
\(P_{x,y}\).


\begin{proposition}\label{prop:index}
Let \(x,y,z\) be positive integers satisfying
\(x^3+y^2=z^2\), with \(\gcd(x,y)=1\) and \(x\) even.
Let \(\alpha\) be the real root of \(P_{x,y}\)
and put \(R=\Z[\alpha]\). The normalization of \(R\)
is \(\OK\), and
\[
 [\OK:R]=z,\qquad \Disc(R)=-108z^2,\qquad \Disc(\OK)=-108.
\]
In particular, for every \(p>3\),
\[
 v_p(\Disc(R))=2v_p(z),\qquad v_p(\Disc(\OK))=0.
\]
\end{proposition}

\begin{proof}
Recall from the proof of Proposition~\ref{prop:param}
that \(\alpha=\pm\beta\), where
\(\beta=u\theta-v\theta^2\) and \(\theta=\sqrt[3]{2}\). 
The field \(K\) has integral basis \(1,\theta,\theta^2\) and
discriminant \(-108\). Now
\[
 \beta^2=-4uv+2v^2\theta+u^2\theta^2.
\]
The determinant expressing \(1,\beta,\beta^2\) in the integral
basis is
\[
 \det\begin{pmatrix}
  1&0&-4uv\\
  0&u&2v^2\\
  0&-v&u^2
 \end{pmatrix}
 =u^3+2v^3=z.
\]
This proves the index formula. The integral closure of \(R\) in its
fraction field \(K\) is \(\OK\), since \(R\) is integral over \(\Z\).
The discriminant of a suborder is
the field discriminant multiplied by the square of its index.
Equivalently, the polynomial discriminant is
\[
 -4(3x)^3-27(2y)^2=-108(x^3+y^2)=-108z^2.
\]
\end{proof}

The construction of generators of trace zero in a fixed cubic field also occurs in Rubin and Silverberg's study of elliptic curves with a prescribed mod \(2\) representation \cite[proof of Theorem 1]{RubinSilverberg}. In Section 3, we will construct a Belyi map and explain how it arises naturally from this family of elliptic curves.

\begin{remark}
One can in fact express all three integers \(x,y,z\)
as indices of lattices associated with \(\alpha\).
Writing \(\alpha=r\theta+s\theta^2\), with \(r,s\in\Z\),
and setting
\[
  \alpha^\star=r\theta-s\theta^2,\qquad
  \Lambda_\alpha=\Z+\Z\alpha+\Z\alpha^\star,
\]
one obtains
\[
  \begin{aligned}
    x=[\OK:\Lambda_\alpha],\qquad
    y=[\OK:\Z[\alpha^\star]],\qquad
    z=[\OK:\Z[\alpha]].
  \end{aligned}
\]
Thus both the height and the radical of the triple
\((x^3,y^2,z^2)\) can be expressed in terms of the
indices of three lattices associated with a single
element \(\alpha\) of the fixed cubic field \(K\).
Two of these lattices are monogenic orders, whereas
\(\Lambda_\alpha\) need not be an order.
\end{remark}


\paragraph{What normalization retains.}
In the geometric setting, Tan distinguishes the branch divisor of
the normalized triple cover from the image of the non-normal locus
of its cubic model \cite[Theorem~1.3(2) and (6)]{Tan}.
When \(a\) is a cube and \(b,c\) are squares, his formulas give
no branch divisor, whereas the image of the non-normal locus is
supported on the divisor of the square root of \(c\).
Our family exhibits the arithmetic counterpart of this phenomenon
away from the primes \(2\) and \(3\), as the index formula shows.

Both \(\Spec R\) and its normalization \(\Spec\OK\) map to
\(\Spec\Z\) with degree three. At a prime
\(p>3\) dividing \(z\), the former is not normal and is not \'etale,
whereas the latter is \'etale. More precisely,
\[
 \operatorname{length}_{\Z_p}
 \bigl((\OK\otimes\Z_p)/(R\otimes\Z_p)\bigr)=v_p(z).
\]
Thus the primes in \(z\) and their multiplicities are recoverable
from the inclusion \(R\subset\OK\), even though the ramified primes
of \(K/\Q\) are fixed. At a prime \(p>3\) dividing \(x\) or
\(y\), primitivity implies \(p\nmid z\). Such a prime enters the
radical although it divides neither discriminant.

For example \(u=5,\ v=4\) gives
\[
 40^3+3^2=253^2,\qquad P(W)=W^3+120W+6,\qquad 253=11\cdot23.
\]
The primes \(11,23\) divide the index and disappear from the
discriminant on normalization. The prime \(5\) enters through \(40\)
but does not divide even the polynomial discriminant. The normalized
field ramifies only at \(2,3\). All five primes occur in the radical, since
\[
 \rad(40\cdot3\cdot253)=2\cdot3\cdot5\cdot11\cdot23.
\]

The prime \(3\) can occur in both contributions. For the solution
\((2,1,3)\), the field discriminant is \(-108\) and the index of
\(\Z[\alpha]\) is \(3\). Thus both terms in the discriminant--index
formula contribute to \(v_3(\Disc(P_{2,1}))=3+2=5\).
Over \(\Spec\Z\) the integral basis and this formula answer the
normalization question for the chosen model.

\paragraph{The \(abc\) inequality in terms of \(u,v\).}
We now rewrite the inequality in Theorem~\ref{thm:main}
in terms of the parameters \(u,v\) introduced in Proposition~\ref{prop:param}.
 Recall that the
primitive positive solutions of \(x^3+y^2=z^2\) with \(x\) even
are given by
\[
  x=2uv,\qquad y=|u^3-2v^3|,\qquad z=u^3+2v^3,
\]
where \(u,v\) are positive coprime integers and \(u\) is odd.

\begin{lemma}\label{lem:radical}
The following assertions are equivalent:
\begin{enumerate}
\item For every \(\varepsilon>0\), there exists
\(C_\varepsilon>0\) such that, for all positive integers
\(x,y,z\) satisfying \(x^3+y^2=z^2\), \(\gcd(x,y)=1\),
and \(x\) even, we have
\[
  z^2\le C_\varepsilon\,\rad(xyz)^{1+\varepsilon}.
\]
\item For every \(0<\eta<1\), there exists \(c_\eta>0\)
such that, for all coprime positive integers \(u,v\)
with \(u\) odd, we have
\[
  \rad\bigl(2uv(u^6-4v^6)\bigr)
  \ge c_\eta\,\max(u,v)^{6-\eta}.
\]
\end{enumerate}
\end{lemma}

\begin{proof}
Put \(H=\max(u,v)\) and
\(R=\rad\bigl(2uv(u^6-4v^6)\bigr)\). The formulas above give
\[
  \rad(xyz)=R,\qquad H^6\le z^2\le9H^6.
\]
Thus assertion~1 implies
\(H^6\le C_\varepsilon R^{1+\varepsilon}\).
Conversely, a bound \(H^6\le D_\varepsilon R^{1+\varepsilon}\)
implies \(z^2\le9D_\varepsilon R^{1+\varepsilon}\).
Assertion~1 is therefore equivalent to
\[
  R\ge D_\varepsilon^{-1/(1+\varepsilon)}
       H^{6/(1+\varepsilon)}.
\]
Given \(0<\eta<1\), take \(\varepsilon=\eta/(6-\eta)\).
Then \(6/(1+\varepsilon)=6-\eta\), and the last bound gives
assertion~2. Conversely, for \(0<\varepsilon<1/5\), take
\(\eta=6\varepsilon/(1+\varepsilon)\), so \(0<\eta<1\).
Assertion~2 yields \(R\ge c_\eta H^{6/(1+\varepsilon)}\).
Raising to the power \(1+\varepsilon\) and using \(z^2\le9H^6\)
gives assertion~1 for this \(\varepsilon\). These small positive
values suffice for every larger \(\varepsilon\), since \(R\ge1\).
\end{proof}

\begin{remark}
The exponent \(6\) in Lemma~\ref{lem:radical}
can also be explained by a general result on
binary forms, based on Belyi's theorem and
first noted by Elkies \cite[(26)]{Elkies}
and Langevin (see the discussion preceding
\cite[Theorem~5]{Granville}).
Assuming the \(abc\) conjecture, this result
states that, for every homogeneous form
\(F\in\Z[U,V]\) of degree \(d\)
with no multiple roots in
\(\mathbb{P}^1(\overline{\Q})\)
and every \(\eta>0\), one has
\[
  \rad(F(u,v))\gg_{F,\eta}
  \max(|u|,|v|)^{d-2-\eta}
\]
for all coprime integers \(u,v\)
with \(F(u,v)\ne0\).
In our case, the homogeneous form
\[
  F(u,v)=uv(u^3-2v^3)(u^3+2v^3)
\]
has degree \(8\) and no multiple roots,
which explains the exponent \(6-\eta\)
in Lemma~\ref{lem:radical}.
In Section~\ref{sec:transfer},
we prove the converse:
the validity of this radical bound for
this single form, even when restricted
to coprime positive integers \(u,v\)
with \(u\) odd, implies the \(abc\)
conjecture.
\end{remark}

\section[Recovering unrestricted abc]{Recovering unrestricted \(abc\)}\label{sec:transfer}

The aim of this section is to prove the converse implication
in Theorem~\ref{thm:main}:

\begin{proposition}\label{prop:transfer}
From any positive primitive triple \(a+b=c\) one can construct a
triple $x,y,z$ as in Proposition~\ref{prop:param} such that
\[
 z^2\asymp c^{18},\qquad
 \rad(xyz)\ll c^{17}\rad(abc),
\]
with absolute implied constants.
\end{proposition}

Starting from an arbitrary primitive triple \(a+b=c\),
our aim is therefore to construct a primitive positive integer
solution of \(x^3+y^2=z^2\) with \(x\) even, while
controlling its height and radical in terms of those
of the original triple.
The construction relies on the ramification properties
of a Belyi map, which we introduce in the following
subsection. 

\subsection{The map on the parameter line}\label{subsec:tmap}

The aim of this subsection is to construct a rational
map from the parameter line of primitive triples
\(a+b=c\), with coordinate \(\tau=a/c\), to the parameter
line of the family described in
Proposition~\ref{prop:param}, with coordinate \(w=u/v\).
We will see that the ramification properties of a Belyi
map play a central role in this construction.

In his study of triple covers,
Tan \cite[Section~1.2]{Tan} associates the elliptic curve
\[
  Y^2=W^3+3sW+2t.
\]
to the cubic equation defining a triple cover (where, as in our work, $s,t$ are constructed from 
triples of sections such that $a+b=c$).
Dividing the usual \(j\)-invariant of the elliptic curve by \(1728\),
Tan obtains the normalized invariant
\[
  j(s,t)=\frac{s^3}{s^3+t^2}=\frac{a}{c}.
\]
In Tan's geometric setting, this rational function
encodes the minimal triple cover data, up to
equivalence, whenever \(j\ne0\).

We now study this invariant for the family of cubic
polynomials introduced in Section \ref{sec:orders}. 
For the restricted family, this is \(j(x,y)=x^3/z^2\).
Using the parametrization of Proposition~\ref{prop:param}
and setting \(w=u/v\), we obtain
\[
 J(w)=\frac{8w^3}{(w^3+2)^2},\qquad
 1-J(w)=\frac{(w^3-2)^2}{(w^3+2)^2}.
\]
Write \(T=\{0,1,\infty\}\) and \(D=J^{-1}(T)\), considered as a set
of geometric points. The points \(w=0,\infty\) lie above \(0\)
with multiplicity three. The three roots of \(w^3=2\) lie above \(1\)
and those of \(w^3=-2\) above \(\infty\), all with multiplicity two.
The contribution of these eight points to the degree
of the ramification divisor is
\(2(3-1)+6(2-1)=10\).
By the Riemann--Hurwitz formula, the ramification divisor
of the degree-six map \(J\) has degree \(2\cdot6-2=10\).
Hence there are no other ramification points.
 Thus Tan's invariant, restricted to this
family, defines a Belyi map: all its branch values belong to \(T\).
We now use this ramification property to construct a
rational map \(w=\phi(\tau)\) yielding the triples
of Proposition~\ref{prop:transfer}.

Given a primitive triple \(a+b=c\), we set \(n=c\)
and choose \(m\) among \(a,b\) so that \(m\) and \(n\)
have opposite parity. 
This choice will ensure that the integer \(u\)
constructed in the next subsection is odd, as
required in Proposition~\ref{prop:param}.
We thus write \(m+(n-m)=n\) and put \(\tau=m/n\) (this is $a/c$ or $b/c$ depending on the parity).
On the parameter line with homogeneous coordinates
\([M:N]\) and affine coordinate \(\tau=M/N\), the
points \(0,1,\infty\) are defined respectively by
the linear forms \(M,N-M,N\).
Evaluating these forms at \((m,n)\) gives the three
integers \(m,n-m,n\), whose product is \(abc\).

To control the radical of the triple
\((x^3,y^2,z^2)\) that we wish to construct
in terms of \(\rad(abc)\), we seek a rational map
\(w=\phi(\tau)\) satisfying two properties.

$\bullet$ First, we require that \(\phi\) maps the three points
\(0,1,\infty\) of the \(\tau\)-line into \(D\).
The inverse image of \(T\) under \(J\circ\phi\)
then contains these three points.
Consequently, the homogeneous linear forms
\(M,N-M,N\) occur among the factors of the
homogeneous polynomials defining the three fibers
of \(J\circ\phi\) above \(T\).
Evaluating these linear forms at \((m,n)\)
gives the factors \(m,n-m,n\), whose contribution
to the upper bound for \(\rad(xyz)\) can therefore
be accounted for by \(\rad(abc)\).

$\bullet$ Second, we require that all the branch values
of \(\phi\) belong to \(D\).
Since \(J\) is a Belyi map, this condition ensures
that the composition \(J\circ\phi\) is also a
Belyi map.

The importance of the Belyi property here is that,
among rational maps from \(\mathbb P^1\) to itself
of a given degree \(d\), Belyi maps minimize the
number of distinct geometric points lying above
\(0,1,\infty\).
Indeed, by the Riemann--Hurwitz formula, this
number is at least \(d+2\), with equality precisely
for Belyi maps  (see \cite[Section~2, p.~998]{Granville}).

Thus the first condition allows us to isolate
the factors arising from the original triple,
whereas the second minimizes the total degree
of the remaining distinct factors.
To construct a map satisfying these two conditions,
we consider the family of degree-three rational maps
\[
  \phi_\lambda(\tau)
  =\lambda\,\frac{1-\tau^3}{\tau},
\]
where \(\lambda\in\Q^\times\) is a parameter
to be determined.
The map \(\phi_\lambda\) sends \(0,1,\infty\)
to \(\infty,0,\infty\), respectively.
Thus the first condition is satisfied for every
nonzero value of \(\lambda\).

Since
\[
  \phi_\lambda'(\tau)
  =-\lambda\frac{1+2\tau^3}{\tau^2},
\]
the three finite ramification points satisfy
\(2\tau^3=-1\).
Each has ramification index two, and
\(\tau=0\) is an unramified simple pole.

We now compute the corresponding branch values.
Since \(\tau^3=-1/2\) at each of these three
ramification points, we obtain
\[
  w=\phi_\lambda(\tau)=\frac{3\lambda}{2\tau},
  \qquad
  w^3=-\frac{27\lambda^3}{4}.
\]
Taking \(\lambda=2/3\), we obtain \(w^3=-2\).
Thus these three branch values belong to \(D\).
The remaining ramification point,
\(\tau=\infty\), is a double pole and maps
to \(w=\infty\), which also belongs to \(D\).
Hence the second condition is satisfied.

We have thus constructed the rational map
\(\phi=\phi_{2/3}\), given by
\[
  \phi(\tau)=\frac{2(1-\tau^3)}{3\tau},
\]
such that the composition \(J\circ\phi\)
is a Belyi map of degree \(18\).

Its three fibers above \(T\) have total
multiplicity \(54\).
By the Riemann--Hurwitz formula, their contribution
to the degree of the ramification divisor is
\(2\cdot18-2=34\), so they contain
\(54-34=20\) distinct geometric points.
Three of them are the points \(0,1,\infty\)
of the \(\tau\)-line.
After accounting for the contribution of
\(\rad(mn(n-m))=\rad(abc)\), the remaining
seventeen points explain the exponent \(17\)
in the radical estimate established in the
next subsection.

In particular, the three finite ramification
points of \(\phi\) lie above double poles of \(J\).
They are therefore poles of order four of
\(J\circ\phi\).
This explains why the cubic factor \(2m^3+n^3\)
appears squared in the numerator of the expression
for \(z\) in the next subsection, whereas it
needs to be counted only once in the radical
estimate.

The preceding construction can be summarized
as follows.

\begin{proposition}\label{prop:belyi}
Let
\[
  \phi(\tau)=\frac{2(1-\tau^3)}{3\tau}
  \qquad\text{and}\qquad
  f=J\circ\phi.
\]
Then \(f\) is a Belyi map of degree \(18\),
defined over \(\Q\).
The reduced inverse image of \(T=\{0,1,\infty\}\)
under \(f\) consists of twenty geometric points,
including \(0,1,\infty\).

Write \(f\) in homogeneous coordinates as
\[
  f([M:N])=[A(M,N):C(M,N)],
\]
where \(A,C\in\Q[M,N]\) are homogeneous forms of
degree \(18\) with no common factor, and set \(B=C-A\).
Then the squarefree part of the product \(ABC\)
is, up to a nonzero constant,
\[
  MN(N-M)G(M,N),
\]
where \(G\) is a squarefree homogeneous polynomial
of degree \(17\), coprime to \(MN(N-M)\).
\end{proposition}

In the next subsection, we translate this geometric
result into arithmetic estimates.
The degree \(18\) of the map \(f\) governs the height
of the constructed triple, while the degree \(17\)
of \(G\) governs the contribution of the additional
factors to its radical.
 
 \begin{remark}
This use of ramification to control distinct
factors belongs to the framework of
Langevin \cite[Theorem~7]{Langevin}.
Ellenberg \cite{Ellenberg} proves that,
for each fixed positive integer \(N\),
restricting \(abc\) to triples with
\(N\mid abc\) also suffices.
Here the substitution imposes the cube
and square conditions as well as the
parity condition selecting the desired
cubic field.
\end{remark}

\begin{remark}[Minimal degree of the auxiliary map]
One can show that, for the fixed Belyi map \(J\),
the map \(\phi\) constructed above has minimal
degree among nonconstant rational maps
\(h\colon\mathbb P^1\to\mathbb P^1\) defined over
\(\Q\) such that \(h(T)\subset D\) and
\(J\circ h\) is a Belyi map.

The arithmetic significance of this observation
is that a map \(h\) of degree \(k\) satisfying
these two conditions would lead, provided that
the arithmetic normalization can be controlled,
to estimates of the form
\[
  z^2\asymp c^{6k},\qquad
  \rad(xyz)\ll c^{6k-1}\rad(abc).
\]
A map of smaller degree would therefore reduce
the growth of the height of the constructed triple.
The choice \(k=3\) is thus optimal within this
geometric construction.
\end{remark}

\begin{remark}[Elliptic curves with a fixed mod~\(2\)
representation]
Besides its role in the proof of our main theorem,
the Belyi map \(J\) admits an interpretation in terms
of elliptic curves.
Let
\[
  E_0:\quad Y^2=X^3-2.
\]
To each primitive positive integer solution of
\(x^3+y^2=z^2\) with \(x\) even, we associate the
elliptic curve
\[
  E_{x,y}:\quad Y^2=X^3+3xX+2y.
\]
Since
\[
  \Q[W]/(P_{x,y})\simeq\Q[W]/(W^3-2)\simeq K,
\]
the Galois modules \(E_{x,y}[2]\) and \(E_0[2]\)
are isomorphic. Indeed, the nonzero points of
\(2\)-torsion correspond to the roots of the
respective cubic polynomials
\cite[Lemma~4]{RubinSilverberg}.

More generally, Rubin and Silverberg
\cite[Theorem~1]{RubinSilverberg} describe all elliptic
curves over \(\Q\) with a prescribed mod~\(2\)
representation. Applied to \(E_0\), their construction
gives, up to isomorphism over \(\Q\), the family
\[
  \mathcal E_{u,v}:\quad
  Y^2=X^3+6uvX-2(u^3-2v^3),
\]
where \(u,v\) are rational numbers, not both zero.
Setting \(w=u/v\), with \(w=\infty\) if \(v=0\),
we obtain
\[
  \frac{j(\mathcal E_{u,v})}{1728}
  =\frac{8u^3v^3}{(u^3+2v^3)^2}
  =J(w).
\]
Thus the Belyi map \(J\) describes the normalized
\(j\)-invariants of elliptic curves over \(\Q\)
whose mod~\(2\) representation is isomorphic
to that of \(E_0\).

\end{remark}

\subsection{The integral substitution and the radical estimate}

\begin{proof}[Proof of Proposition~\ref{prop:transfer}] Let us prove that from any positive primitive triple \(a+b=c\) one can construct a
triple $x,y,z$ as in Proposition~\ref{prop:param} such that
\[
 z^2\asymp c^{18},\qquad
 \rad(xyz)\ll c^{17}\rad(abc),
\]
with absolute implied constants.

As in Section \ref{subsec:tmap}, let us define \(n=c\) and choose \(m\) from \(a,b\) of parity opposite to \(n\).
If \(n\) is even, both summands are odd by primitivity. If \(n\)
is odd, exactly one summand is even. Thus \(0<m<n\),
\(\gcd(m,n)=1\), and \(mn(n-m)=abc\). On writing \(\phi(m/n)=U/V\),
we obtain the integral forms
\[
 U=2(n^3-m^3),\qquad V=3mn^2.
\]
Put \(d=\gcd(U,V)\), \(u=U/d\), and \(v=V/d\).
Since \(\gcd(n^3-m^3,mn^2)=1\), we have \(d\mid6\).
Moreover \(v_2(U)=1\) and \(V\) is even. Thus \(u\) is odd and
the resulting triple is primitive. By Proposition~\ref{prop:param}, the integers
\[
  x=2uv,\quad y=|u^3-2v^3|,\quad z=u^3+2v^3
\]
form a primitive positive integer solution of
\(x^3+y^2=z^2\), with \(x\) even.

The choice of the cubic forms \(U,V\), dictated by
the construction of \(\phi\), gives the following
remarkable factorization:
\[
  U^3+2V^3=2(2m^3+n^3)^2(4n^3-m^3).
\]
As predicted by the ramification properties of
\(\phi\), a cubic factor occurs with multiplicity two.
For \(0<m<n\), the factor \(2m^3+n^3\) lies between \(n^3\) and
\(3n^3\), and \(4n^3-m^3\) lies between \(3n^3\) and \(4n^3\).
 By Proposition~\ref{prop:param}, we have
\[
  z=u^3+2v^3=\frac{U^3+2V^3}{d^3}.
\]
Since \(1\le d\le 6\), we obtain
\(z\asymp n^9\); recalling that \(n=c\), we deduce that 
  $z^2\asymp c^{18}$, which proves the first assertion of the proposition.

We now estimate the radical of \(xyz\).
By the parametrization of
Proposition~\ref{prop:param}, we have
\[
  \begin{aligned}
    x&=\frac{2UV}{d^2},\quad
    y&=\frac{|U^3-2V^3|}{d^3},\quad 
    z&=\frac{U^3+2V^3}{d^3}.
  \end{aligned}
\]
Multiplying these three equalities gives
\[
  d^8xyz=2UV|U^3-2V^3|(U^3+2V^3).
\]
Using the factorizations
\[
  \begin{aligned}
    U&=2(n-m)(n^2+nm+m^2),\\
    V&=3mn^2,\\
    U^3+2V^3&=2(2m^3+n^3)^2(4n^3-m^3),
  \end{aligned}
\]
we obtain
\[
  \begin{aligned}
    d^8xyz={}&24mn^2(n-m)(n^2+nm+m^2)\\
    &{}\cdot |U^3-2V^3|\\
    &{}\cdot(2m^3+n^3)^2(4n^3-m^3).
  \end{aligned}
\]
Since every prime divisor of \(xyz\) divides
\(d^8xyz\), we can bound \(\rad(xyz)\) by the
product of the radicals of the factors appearing
on the right-hand side.
Notice that $ \rad(24)=6$
and
\[
  \rad(mn^2(n-m))
  =\rad(mn(n-m))=\rad(abc).
\]
Moreover, the radical of \((2m^3+n^3)^2\)
is equal to that of \(2m^3+n^3\).
Bounding the radicals of the remaining factors
by their absolute values, we obtain
\[
  \begin{aligned}
    \rad(xyz)\le {}&
    6\rad(abc)(n^2+nm+m^2)\\
    &{}\cdot |U^3-2V^3|\\
    &{}\cdot(2m^3+n^3)(4n^3-m^3).
  \end{aligned}
\]
The four additional factors are homogeneous forms
of degrees \(2,9,3,3\), respectively.
Since \(0<m<n\), their product is \(O(n^{17})\).
Recalling that \(n=c\), we obtain 
\[
  \rad(xyz)\ll c^{17}\rad(abc),
\]
which is the desired
estimate.
\end{proof}

\begin{proof}[Proof of Theorem~\ref{thm:main}]
Unrestricted \(abc\) implies the stated bound by restriction.
Conversely, suppose the restricted bound holds. For every \(0<\delta<1\)
it gives \(\rad(xyz)\gg_\delta (z^2)^{1-\delta}\).
Proposition~\ref{prop:transfer} therefore yields
\[
 c^{18(1-\delta)}\ll_\delta \rad(xyz)\ll c^{17}\rad(abc).
\]
Dividing by \(c^{17}\) leaves \(c^{1-18\delta}\ll_\delta\rad(abc)\).
For any prescribed \(\varepsilon>0\), choose
\(\delta=\varepsilon/(18(1+\varepsilon))\). Then
\(1-18\delta=1/(1+\varepsilon)\), which gives
\(c\ll_\varepsilon\rad(abc)^{1+\varepsilon}\) for the original triple.
\end{proof}

We now return to the interpretation of primitive
triples in terms of cubic fields introduced in
Section~1.
Theorem~\ref{thm:main} has the following consequence.

\begin{corollary}
The \(abc\) conjecture over \(\Q\) is equivalent
to its restriction to ordered primitive positive
triples \(a+b=c\) whose associated rational cubic
algebra
\[
  \Q[W]/(W^3+3abW+2ab^2)
\]
is isomorphic to \(K=\Q(\sqrt[3]{2})\).
\end{corollary}

\begin{proof}
By Proposition~\ref{prop:param}, this family
contains all the triples \((x^3,y^2,z^2)\)
considered in Theorem~\ref{thm:main}.
The assertion therefore follows immediately
from that theorem.
\end{proof}

\section{Large height-to-radical ratios and density}\label{sec:consequences}

\subsection{Unconditional examples}

Let \(H=z^2\) denote the height of the triple
\((x^3,y^2,z^2)\) constructed in
Proposition~\ref{prop:transfer}. Dividing the two estimates of
Proposition~\ref{prop:transfer} gives
\begin{equation}\label{eq:ratio}
  \frac{H}{\rad(xyz)}\gg\frac{c}{\rad(abc)},
  \qquad \log H=18\log c+O(1).
\end{equation}
Thus, if the original triple \((a,b,c)\) has an unusually small
radical relative to its height, the ratio of the height to the
radical of the constructed triple \((x^3,y^2,z^2)\) is bounded
below by an absolute positive constant times that of the
original triple.
The transfer construction therefore allows us to obtain
quantitative lower bounds for the height-to-radical ratio
within our family from known bounds for general \(abc\) triples.
The point is to express these bounds in terms of the new height
\(H\), which is of order \(c^{18}\).
We illustrate this using a result of Bright.

\begin{corollary}\label{cor:bright}
For every \(0<k<6.563/\sqrt{18}\) there are infinitely many
primitive positive solutions of \(x^3+y^2=z^2\) with \(x\) even
such that, with \(H=z^2\),
\[
 \frac{H}{\rad(xyz)}
 \gg_k \exp\!\left(k\,\frac{\sqrt{\log H}}{\log\log H}\right).
\]
\end{corollary}

\begin{proof}
Bright \cite{Bright} constructs infinitely many primitive positive
triples \(a+b=c\) with
\[
  \frac{c}{\rad(abc)}>
  \exp\!\left(6.563\,\frac{\sqrt{\log c}}{\log\log c}\right).
\]
Their heights tend to infinity along a sequence. By \eqref{eq:ratio},
so do the heights \(H\) of the corresponding constructed triples.
Since \(\log H=18\log c+O(1)\), we have
\[
 \frac{\sqrt{\log c}}{\log\log c}
 =\left(\frac{1}{\sqrt{18}}+o(1)\right)
   \frac{\sqrt{\log H}}{\log\log H}.
\]
For any fixed \(k<6.563/\sqrt{18}\), the coefficient after
multiplication by \(6.563\) exceeds \(k\) for all sufficiently large
\(H\) along this sequence. The lower bound for \(c/\rad(abc)\)
and the first inequality in \eqref{eq:ratio} give the result.
\end{proof}

The factor \(1/\sqrt{18}\) in the constant of the corollary
reflects the increase in height in Proposition~\ref{prop:transfer}.
The corollary does not improve Bright's bound for general
\(abc\) triples; it shows that a bound of the same asymptotic
form holds within our restricted family.

\paragraph{A direct elementary example.}
A weaker lower bound for the height-to-radical ratio can also
be obtained directly from the parametrization in
Proposition~\ref{prop:param}, without using the transfer
construction. Take \(u=1\) and \(v=2^r\), where \(r\) is a positive
integer. Since \(u,v\) are coprime and \(u\) is odd, this gives the
primitive positive solution
\[
  x=2^{r+1},\qquad
  y=2^{3r+1}-1,\qquad
  z=2^{3r+1}+1.
\]
The radical of \(x\) is constant. To obtain a small radical
of \(y\) relative to \(y\) itself, we choose \(r\) so that
\(3r+1=4\cdot25^j\), where \(j\ge1\) is an integer.
This defines a positive integer \(r\), since \(25^j\equiv1\pmod3\).
Then \(y=16^{25^j}-1\). By the lifting-the-exponent lemma,
\[
  v_5(y)=v_5(16-1)+v_5(25^j)=1+2j.
\]
Consequently \(\rad(y)\le y/25^j\). Since \(\rad(x)=2\)
and \(\rad(z)\le z\), we obtain
$
  \rad(xyz)\le\frac{2yz}{25^j}.
$
As \(z>y\), it follows that
\[
  \frac{z^2}{\rad(xyz)}\ge\frac{25^jz}{2y}
  >\frac{25^j}{2}.
\]
On the other hand, with \(H=z^2\), we have
$
  \log H=8\cdot25^j\log 2+O(1).
$
Thus we obtain infinitely many primitive positive solutions
with \(x\) even for which
\[
  \frac{H}{\rad(xyz)}\gg\log H.
\]
This example exhibits large height-to-radical ratios directly
in the fixed-field family. Corollary~\ref{cor:bright} yields a
stronger lower bound, growing faster than every fixed power
of \(\log H\) along a sequence.

In terms of the order \(R=\Z[\alpha]\) of the model \(P_{x,y}\),
the estimate that remains equivalent to \(abc\) is
\[
 [\OK:R]^2\ll_\varepsilon
 \rad\!\left(xy[\OK:R]\right)^{1+\varepsilon}.
\]
The index determines the height and the contribution from \(z\).
The inequality asks how small the joint radical can be as the
generator varies.

\subsection{Counting the restricted family}

We quantify how sparse the family in
Theorem~\ref{thm:main} is among all primitive \(abc\) triples,
when both families are counted with the same height bound.

\begin{proposition}\label{prop:counting}
Let \(N_{\mathrm{abc}}(B)\) count the ordered primitive positive
triples \(a+b=c\) with \(c\le B\), and let \(N_{\mathrm{even}}(B)\) count those
of the form \((x^3,y^2,z^2)\), with \(x\) even and \(z^2\le B\).
Then
\[
  \lim_{B\to\infty}\frac{N_{\mathrm{abc}}(B)}{B^2}
  =\frac3{\pi^2},
  \qquad
  \lim_{B\to\infty}\frac{N_{\mathrm{even}}(B)}{B^{1/3}}
  =\kappa>0,
\]
where
\[
  \kappa=\frac4{\pi^2}
  \operatorname{Area}\{(r,s)\in\mathbb R_{>0}^2:r^3+2s^3\le1\}.
\]
In particular, \(N_{\mathrm{even}}(B)/N_{\mathrm{abc}}(B)\) tends to zero.
\end{proposition}

\begin{proof}
The first limit is the classical estimate for
\(\sum_{2\le c\le B}\varphi(c)\).
By Proposition~\ref{prop:param}, the second count is that of
coprime positive pairs \(u,v\), with \(u\) odd, satisfying
\(u^3+2v^3\le B^{1/2}\).
Uniqueness of \((u,v)\) ensures that each ordered triple is counted
once. Put \(T=B^{1/6}\) and let \(\Omega\) be the region in the
formula for \(\kappa\). The pairs lie in \(T\Omega\). The condition
at \(2\) is exactly that \(u\) be odd, which has density \(1/2\).
At an odd prime \(p\) we exclude pairs with both coordinates
divisible by \(p\). This gives the density
\[
 \frac12\prod_{p>2}(1-p^{-2})
  =\frac{1}{2(1-2^{-2})\zeta(2)}=\frac4{\pi^2}.
\]
For details, apply M\"obius inversion over odd common divisors
\(d\le T\). The number of points of \((T/d)\Omega\) with first
coordinate odd is
\(\tfrac12\operatorname{Area}(\Omega)(T/d)^2+O(T/d+1)\),
since \(\Omega\) has piecewise smooth boundary. Summing the errors
gives \(O(T\log(2T))\), and the absolutely convergent main term
gives the displayed density times \(\operatorname{Area}(\Omega)T^2\).
Since \(T^2=B^{1/3}\), the second limit follows.
\end{proof}

Thus the family sufficient for \(abc\) in
Theorem~\ref{thm:main} has density zero among all primitive
\(abc\) triples. The count \(N_{\mathrm{even}}(B)\) refers specifically
to the primitive even solutions selected in Theorem~\ref{thm:main}.


\begin{thebibliography}{9}

\bibitem{Beukers}
F. Beukers, The Diophantine equation \(Ax^p+By^q=Cz^r\),
\emph{Duke Math. J.} \textbf{91} (1998), 61--88.

\bibitem{Bright}
C. Bright, \href{https://doi.org/10.4153/S0008439523000784}
{A new lower bound in the \(abc\) conjecture},
\emph{Canad. Math. Bull.} \textbf{67} (2024), 369--378.

\bibitem{Elkies}
N.~D. Elkies,
$ABC$ implies Mordell,
\emph{Int. Math. Res. Not.} (1991),
no.~7, 99--109.

\bibitem{Ellenberg}
J. S. Ellenberg, Congruence ABC implies ABC,
\emph{Indag. Math. (N.S.)} \textbf{11} (2000), 197--200.

\bibitem{Granville}
A. Granville, \href{https://doi.org/10.1155/S1073792898000592}
{\(ABC\) allows us to count squarefrees},
\emph{Int. Math. Res. Not.} \textbf{1998}, no.~19, 991--1009.

\bibitem{Langevin}
M. Langevin, Imbrications entre le th\'eor\`eme de Mason,
la descente de Belyi et les diff\'erentes formes de la conjecture
\((abc)\), \emph{J. Th\'eor. Nombres Bordeaux} \textbf{11} (1999),
91--109.


\bibitem{RubinSilverberg}
K. Rubin and A. Silverberg,
\href{https://doi.org/10.1090/S0002-9939-00-05539-8}
{Mod \(2\) representations of elliptic curves},
\emph{Proc. Amer. Math. Soc.} \textbf{129} (2001), 53--57.

\bibitem{Tan}
S.-L. Tan, Triple covers on smooth algebraic varieties,
\emph{AMS/IP Stud. Adv. Math.} \textbf{29} (2002), 143--164.

\end{thebibliography}
\end{document}